\documentclass[12pt]{article}
\usepackage[
top=2.5cm,
bottom=3cm,
left=2.5cm,
right=2.5cm,
centering
]{geometry}
\usepackage[utf8]{inputenc}
\usepackage[T1]{fontenc}
\usepackage{authblk}
\usepackage{lmodern}
\usepackage{amsmath,amssymb,amsthm,mathtools}
\usepackage{booktabs,array,tabularx}
\usepackage{enumitem}
\usepackage{microtype}
\usepackage{tikz}
\setlist{nosep}

\usepackage[colorlinks=true,  
linkcolor=blue,   
citecolor=blue,    
urlcolor=cyan,    
bookmarks=true,   
pdftitle={Your Document Title}, 
pdfauthor={Your Name}]{hyperref} 

\newtheorem{theorem}{Theorem}[section]
\newtheorem{lemma}[theorem]{Lemma}
\newtheorem{proposition}[theorem]{Proposition}

\newtheorem{claim}{Claim}[section]

\newcommand{\mis}{\operatorname{mis}}

\newcommand{\MIS}{\operatorname{MIS}}

\begin{document}
	
	\pagestyle{empty}
	
	\begin{center}
		{\Large\bfseries
			Maximal and maximum independent sets in true-twin-free graphs\par}
		
		\vspace{5mm}
		
		\begingroup
		\renewcommand{\thefootnote}{\fnsymbol{footnote}}
		
		{\normalsize
			Jianhua Tu$^{1}$, 
			Lei Zhang$^{2,}$\footnote[1]{Corresponding author.\\\indent \ \  
				E-mail addresses: tu@btbu.edu.cn (J. Tu),
				zhanglei04@tyut.edu.cn (L. Zhang).}\par}
		
		\endgroup
		
		\vspace{3mm}
		
		{\small
			$^{1}$School of Mathematics and Statistics, Beijing Technology and Business University,\\
			Beijing 100048, China\\[2mm]
			$^{2}$Department of Mathematics, Taiyuan University of Technology,\\
			Taiyuan 030024, China\par}
	\end{center}
	
	\begin{abstract}
		For a graph $G$, let $\mis(G)$ and $\mis_\alpha(G)$ denote the
		numbers of maximal and maximum independent sets, respectively.
		Two distinct vertices of a graph are called true twins if they
		have the same closed neighbourhood. A graph is true-twin-free if
		it contains no pair of true twins.
		A classical result of Moon and Moser determines the maximum
		values of both $\mis(G)$ and $\mis_\alpha(G)$ among all graphs
		of order $n$. In each extremal graph, all but at most four
		vertices belong to triangle components, and any two vertices
		in the same triangle component are true twins.
		Motivated by this observation, we determine the maximum values
		of $\mis(G)$ and $\mis_\alpha(G)$ among all true-twin-free
		graphs of order $n$ for sufficiently large $n$, and characterize
		all extremal graphs. We show that all extremal graphs are
		connected, while both maximum values remain of order $3^{n/3}$.
		
		\vskip 3mm
		
		
		\vskip 3mm
		
	\end{abstract}

	\baselineskip=0.24in

	\section{Introduction}\label{sec:intro}
	
	All graphs in this paper are finite and simple.  We follow
	Bondy and Murty~\cite{Bondy2008} for terminology and notation not defined
	here.
	
	For a graph $G$,
	we write $V(G)$ and $E(G)$ for its vertex and edge sets, and
	$N_G(v)$ and $N_G[v]$ for the open and closed neighbourhoods of a
	vertex $v$, respectively. An \emph{independent set} is a set of
	pairwise nonadjacent vertices, and the \emph{independence number}
	$\alpha(G)$ is the maximum size of an independent set of $G$.
	An independent set is \emph{maximal} if it is not properly contained
	in another independent set, and \emph{maximum} if it has size
	$\alpha(G)$. For two graphs $G$ and $H$, we denote by $G+H$ their disjoint
	union and by $kG$ the disjoint union of $k$ copies of $G$.
	
	We write $\MIS(G)$ and $\MIS_\alpha(G)$ for the families of maximal
	and maximum independent sets of $G$, respectively, and set
	$\mis(G):=|\MIS(G)|$ and
	$\mis_\alpha(G):=|\MIS_\alpha(G)|$.  Thus
	$\mis_\alpha(G)\le\mis(G)$ for every graph $G$.
	In 1965, Moon and Moser~\cite{MoonMoser1965} determined the
	maximum number of maximal independent sets among all graphs
	of order $n$ and characterized the extremal graphs.

	\begin{theorem}[Moon--Moser~\cite{MoonMoser1965}]\label{thm:MM}
		Let $G$ be a graph of order $n\ge3$. Then
		\[
		\mis(G)\le g(n):=
		\begin{cases}
			3^{n/3},&n\equiv0\pmod3,\\
			4\cdot3^{(n-4)/3},&n\equiv1\pmod3,\\
			2\cdot3^{(n-2)/3},&n\equiv2\pmod3.
		\end{cases}
		\]
		Equality holds precisely for
		\[
		\begin{cases}
			\frac n3K_3,
			&n\equiv0\pmod3,\\[1mm]
			K_4+\frac{n-4}{3}K_3
			\quad\text{or}\quad
			2K_2+\frac{n-4}{3}K_3,
			&n\equiv1\pmod3,\\[1mm]
			K_2+\frac{n-2}{3}K_3,
			&n\equiv2\pmod3.
		\end{cases}
		\]
	\end{theorem}
	
	The problem has since been studied for various classes of graphs,
	including trees, binary trees, connected graphs, bipartite graphs,
	and graphs with a bounded number of cycles. For these results,
	we refer to
	\cite{Furedi1987,Liu1993,Oyewumi2026,SaganVatter2006,Wilf1986}.
	Further extremal results have been obtained for graphs with
	prescribed parameters, such as the number of leaves
	\cite{TaletskiiMalyshev2022} and the matching number
	\cite{ShiTuWang2026}.
	
	Hujter and Tuza~\cite{HujterTuza1993} determined the maximum
	number of maximal independent sets among all triangle-free
	graphs of order $n$.
	
	\begin{theorem}[Hujter--Tuza~\cite{HujterTuza1993}]\label{thm:HT}
		Let $G$ be a triangle-free graph of order $n\ge4$.  Then
		\[
		\mis(G)\le
		\begin{cases}
			2^{n/2},&n\text{ is even},\\
			5\cdot2^{(n-5)/2},&n\text{ is odd}.
		\end{cases}
		\]
		Equality holds precisely for
		\[
		\begin{cases}
			\frac n2K_2,&n\text{ is even},\\[1mm]
			C_5+\frac{n-5}{2}K_2,&n\text{ is odd}.
		\end{cases}
		\]
	\end{theorem}
	
	Thus the Moon--Moser bound has order $3^{n/3}$, while the
	triangle-free bound has order $2^{n/2}$. Subsequent work further revealed the role of triangles in
	graphs with a large number of maximal independent sets. An \emph{induced triangle matching} is an induced subgraph
	consisting of pairwise vertex-disjoint triangles, and its size
	is the number of these triangles.
	Kahn and Park~\cite{KahnPark2020} proved a stability result
	for the Moon--Moser theorem, showing that every $n$-vertex
	graph with $3^{n/3-o(n)}$ maximal independent sets contains
	an induced triangle matching covering all but $o(n)$ vertices.
	Palmer and Patk\'os~\cite{PalmerPatkos2023} subsequently
	determined the maximum number of maximal independent sets
	among all graphs of order $n$ containing no induced triangle
	matching of size $t+1$.
	Their result contains both the Moon--Moser and Hujter--Tuza
	theorems as special cases.
	
	These results reveal a close relationship between triangles
	and the number of maximal independent sets in a graph.
	We observe that the extremal graphs in Theorem~\ref{thm:MM}
	share another structural property. Each of them is a
	disjoint union of complete graphs, with all but at most four
	vertices belonging to triangle components. In particular,
	any two vertices in the same component have the same closed
	neighbourhood.
	
	Two distinct vertices $u,v$ of a graph $G$ are called
	\emph{true twins} if $N_G[u]=N_G[v]$. A graph is said to be
	\emph{true-twin-free} if it contains no pair of true twins.
	Motivated by the above observation, we are interested in
	determining the maximum number of maximal independent sets
	among all true-twin-free graphs of order $n$ and characterizing
	the corresponding extremal graphs.
	
	It is worth pointing out that neither of the triangle-free
	and true-twin-free conditions implies the other. For example,
	$K_2$ is triangle-free but its two vertices are true twins,
	whereas a true-twin-free graph may contain arbitrarily many
	vertex-disjoint triangles. In a true-twin-free graph, however,
	any two vertices of a triangle must have distinct sets of
	neighbours outside the triangle.
	A related problem was studied by Cambie and
	Wagner~\cite{CambieWagner2024}, who investigated the minimum
	number of maximal independent sets in twin-free graphs,
	that is, graphs in which no two distinct vertices have
	the same open neighbourhood.
	
	Define
	\[
	F(n):=
	\max\{\mis(G):|V(G)|=n,\ G\text{ is true-twin-free}\}.
	\]
	To illustrate how a true-twin-free graph can contain many
	triangles and admit a large number of maximal independent sets,
	we introduce the following notation. Let $p$ and $q$ be two distinct vertices of a graph $G$.
	For each $x\in V(G)\setminus\{p,q\}$, define the
	\emph{$(p,q)$-signature} of $x$ by
	\begin{equation}\label{eq:signature}
		\sigma(x):=
		\bigl(
		\mathbf 1_{xp\in E(G)},
		\mathbf 1_{xq\in E(G)}
		\bigr)
		\in\{00,01,10,11\}.
	\end{equation}
	Thus the two coordinates record adjacency to $p$ and $q$,
	respectively. For a subgraph $H$ of $G-\{p,q\}$, we call
	\[
	\sigma(H):=\{\sigma(x):x\in V(H)\}
	\]
	the \emph{signature set} of $H$.
	
	If the three vertices of a triangle have distinct signatures,
	say $00,01,10$, then no two of them are true twins.
	An important observation is that the same pair of vertices
	$p,q$ can be used to distinguish the vertices within each of
	arbitrarily many pairwise disjoint triangles. This observation
	plays a key role in our constructions of the extremal graphs.
	
	Our first main result gives the exact value of $F(n)$ for all
	sufficiently large $n$.
	
\begin{figure}[htbp]
	\centering
	\begin{tikzpicture}[
		x=1cm,y=.88cm,font=\small,
		dot/.style={circle,fill=black,inner sep=0pt,outer sep=0pt,minimum size=4pt},
		hub/.style={dot,minimum size=5pt},
		base/.style={black,line width=.75pt},
		pe/.style={blue!70!black,line width=.55pt},
		qe/.style={red!75!black,line width=.55pt},
		opt/.style={dash pattern=on 2.4pt off 1.7pt}
		]
		\newcommand{\drawpq}[1]{%
			\node[hub,label={[inner sep=1pt]above left:$p$}] (p) at (0,1.73) {};
			\node[hub,label={[inner sep=1pt]below left:$q$}] (q) at (0,-1.73) {};
			\node at (0,-2.52) {#1};
		}
		\newcommand{\drawtri}[2]{%
			\node[dot] (a) at (#1,.42) {};
			\node[dot] (b) at (#1,-.42) {};
			\node[dot] (c) at (#2,0) {};
			\draw[base] (a.center)--(b.center);
			\draw[base] (b.center)--(c.center);
			\draw[base] (c.center)--(a.center);
		}
		\newcommand{\triA}[2]{
			\drawtri{#1}{#2}
			\draw[pe] (p)--(a);
			\draw[qe] (q)--(b);
		}
		\newcommand{\triB}[2]{
			\drawtri{#1}{#2}
			\draw[pe] (p)--(c);
			\draw[qe] (b)--(q)--(c);
		}
		\newcommand{\triC}[2]{
			\drawtri{#1}{#2}
			\draw[pe] (a)--(p)--(c);
			\draw[qe] (q)--(c);
		}
		\begin{scope}
			\drawpq{(i)\quad $n=3s$}
			\foreach \d in {-1,1}{
				\begin{scope}[xscale=\d]
					\triA{.66}{1.4}
					\node[dot] (u) at (1.97,0) {};
					\node[dot] (v) at (2.82,0) {};
					\draw[base] (u)--(v);
					\draw[pe] (p)--(u);
					\draw[qe] (q)--(u);
					\ifnum\d<0 \draw[qe] (q)--(v);
					\else       \draw[pe] (p)--(v); \fi
				\end{scope}
			}
			\node at (0,0) {$\cdots$};
		\end{scope}
		\begin{scope}[shift={(7.25,0)}]
			\drawpq{(ii)\quad $n=3s+1$}
			\node[dot] (u) at (-1.97,0) {};
			\node[dot] (v) at (-2.82,0) {};
			\draw[base] (u)--(v);
			\draw[pe] (p)--(u);
			\draw[qe] (u)--(q)--(v);
			\draw[opt] (p)--(q);
			\foreach \xx/\yy in {-.6/-1.38,1.03/1.85}{
				\drawtri{\xx}{\yy}
				\draw[pe] (p)--(a);
				\draw[pe,opt] (p)--(c);
				\draw[qe] (q)--(c);
			}
			\node at (.5,0) {$\cdots$};
		\end{scope}
		\begin{scope}[shift={(0,-5.25)}]
			\drawpq{(iii-a)\quad $n=3s+2$, \quad $pq\in E(G)$}
			\draw[base] (p)--(q);
			\triB{-1.84}{-2.91}
			\triA{-.56}{-1.32}
			\triA{.77}{1.5}
			\triC{1.96}{2.99}
			\node[inner sep=0pt] at (.37,0) {$\cdots$};
		\end{scope}
		\begin{scope}[shift={(7.25,-5.25)}]
			\drawpq{(iii-b)\quad $n=3s+2$, \quad $pq\notin E(G)$}
			\triA{-1.84}{-2.91}
			\draw[pe] (p)--(c);
			\draw[qe] (q)--(c);
			\triB{-.56}{-1.32}
			\triA{.56}{1.32}
			\triC{1.84}{2.91}
			\node at (0,0) {$\cdots$};
		\end{scope}
	\end{tikzpicture}
	\caption{Examples of extremal graphs in Theorem~\ref{thm:F-main}.
		In \textup{(ii)}, the dashed edges may be chosen independently.
		In \textup{(iii-a)}, every triangle component of $G-\{p,q\}$
		contains a vertex of signature $00$, whereas in \textup{(iii-b)},
		the leftmost triangle has signature set $\{01,10,11\}$.}
	\label{fig:extremal-maximal}
\end{figure}
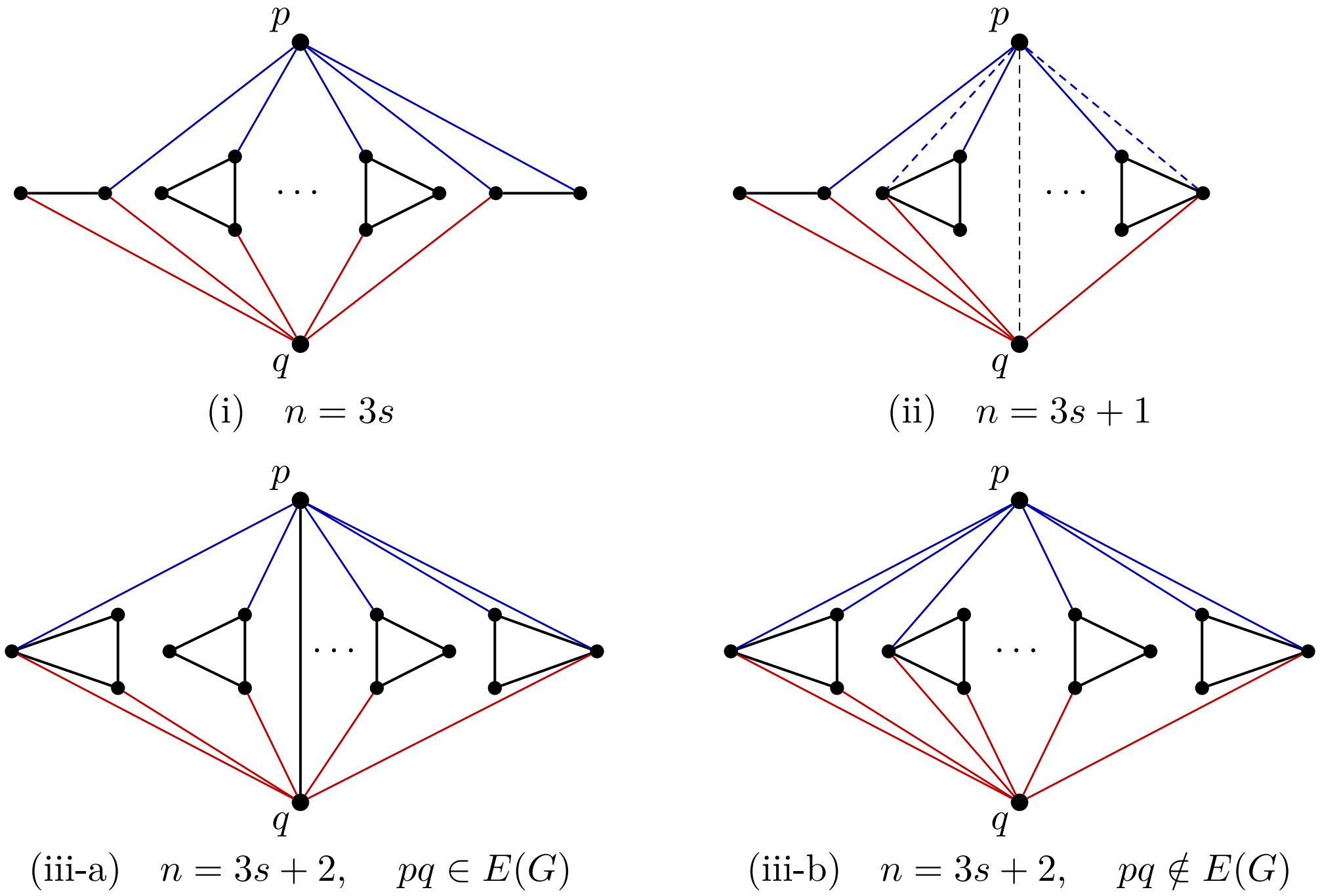

	\begin{theorem}[Maximal independent sets]\label{thm:F-main}
		There exists a constant $n_0$ such that, for every
		$n\ge n_0$,
		\[
		F(n)=
		\begin{cases}
			4\cdot3^{s-2}+2^{s-1}+1,&n=3s,\\
			2\cdot3^{s-1}+2^{s-1},&n=3s+1,\\
			3^s+1,&n=3s+2.
		\end{cases}
		\]
		Moreover, a true-twin-free graph $G$ of order $n$ satisfies
		$\mis(G)=F(n)$ if and only if there exist two distinct vertices
		$p,q\in V(G)$ such that the following conditions hold.
		\begin{enumerate}[label=\textup{(\roman*)}]
			\item If $n=3s$, then $pq\notin E(G)$ and
			\[
			G-\{p,q\}=2K_2+(s-2)K_3.
			\]
			The two $K_2$ components have signature sets $\{01,11\}$ and
			$\{10,11\}$, and every $K_3$ component of $G-\{p,q\}$ has signature set
			$\{00,01,10\}$.
			
			\item If $n=3s+1$, then
			\[
			G-\{p,q\}=K_2+(s-1)K_3.
			\]
			The $K_2$ has signature set $\{01,11\}$, every $K_3$ component of $G-\{p,q\}$ has signature
			set either $\{00,01,10\}$ or $\{00,10,11\}$, and $pq$ may be an
			edge or a nonedge.
			
			\item If $n=3s+2$, then
			\[
			G-\{p,q\}=sK_3.
			\]
			If $pq\in E(G)$, then every triangle of $G-\{p,q\}$
			contains a vertex of signature $00$. If $pq\notin E(G)$,
			then at least one triangle of $G-\{p,q\}$ contains no
			vertex of signature $00$.
		\end{enumerate}
		The extremal graphs are illustrated in Fig.~\ref{fig:extremal-maximal}.
	\end{theorem}

	It is also natural to consider maximum independent sets. In each of the extremal graphs in Theorem~\ref{thm:MM},
	every maximal independent set is maximum. Since $\mis_\alpha(G)\le\mis(G)$ for every graph $G$, it
	follows that the maximum possible value of $\mis_\alpha(G)$ among
	all $n$-vertex graphs is also $g(n)$. The number of maximum independent sets has been studied in several
	graph classes and under various additional conditions; see, for
	example,
	\cite{JouChang2000,MohrRautenbach2018,MohrRautenbach2021,Zito1991}.
	We consider the same true-twin-free restriction and define
	\[
	F_\alpha(n):=
	\max\{\mis_\alpha(G):|V(G)|=n,\ G\text{ is true-twin-free}\}.
	\]
	
	To state our second main result, let $J$ be the graph obtained
	from two vertex-disjoint triangles $A$ and $B$ with
	$V(A)=\{a,a_1,a_2\}$ and $V(B)=\{b,b_1,b_2\}$ by adding
	the edge $ab$.
	
\begin{figure}[htbp]
	\centering
	\begin{tikzpicture}[
		x=.88cm,y=.78cm,font=\small,
		dot/.style={circle,fill=black,inner sep=0pt,outer sep=0pt,minimum size=4pt},
		hub/.style={dot,minimum size=5pt},
		base/.style={black,line width=.75pt},
		pe/.style={blue!70!black,line width=.55pt},
		qe/.style={red!75!black,line width=.55pt}
		]
		\newcommand{\FigTwoPQ}[1]{%
			\node[hub,label={[inner sep=1pt]above left:$p$}] (p) at (0,2) {};
			\node[hub,label={[inner sep=1pt]below left:$q$}] (q) at (0,-2) {};
			\node at (0,-2.85) {#1};
		}
		
		\newcommand{\FigTwoCycle}[3]{%
			\draw[base] (#1.center)--(#2.center);
			\draw[base] (#2.center)--(#3.center);
			\draw[base] (#3.center)--(#1.center);
		}
		
		\newcommand{\FigTwoTriangle}[2]{%
			\node[dot] (u) at (#1,.46) {};
			\node[dot] (v) at (#1,-.46) {};
			\node[dot] (w) at (#2,0) {};
			\FigTwoCycle{u}{v}{w}
			\draw[pe] (p)--(u);
			\draw[qe] (q)--(v);
		}
		
		\begin{scope}
			\FigTwoPQ{(ii)\quad $n=3s+1$}
			
			\node[dot] (x) at (-3.82,0) {};
			\node[dot] (y) at (-2.92,0) {};
			\draw[base] (x)--(y);
			\draw[pe] (x)--(p)--(y);
			\draw[qe] (q)--(y);
			
			\node[dot,label={[font=\scriptsize,inner sep=1pt]above:$a$}]
			(a) at (-.93,0) {};
			\node[dot] (a1) at (-1.73,.46) {};
			\node[dot] (a2) at (-1.73,-.46) {};
			
			\node[dot,label={[font=\scriptsize,inner sep=1pt]above:$b$}]
			(b) at (-.23,0) {};
			\node[dot] (b1) at (.20,-.68) {};
			\node[dot] (b2) at (.92,0) {};
			
			\FigTwoCycle{a}{a1}{a2}
			\FigTwoCycle{b}{b1}{b2}
			\draw[base] (a)--(b);
			\draw[pe] (p)--(b2);
			\foreach \z in {a2,b,b1,b2}{
				\draw[qe] (q)--(\z);
			}
			
			\FigTwoTriangle{1.52}{2.30}
			\node[inner sep=0pt] at (2.71,0) {$\cdots$};
			\FigTwoTriangle{3.18}{3.96}
		\end{scope}
		
		\begin{scope}[shift={(8.5,0)}]
			\FigTwoPQ{(iii)\quad $n=3s+2$}
			
			\node[dot,label={[font=\scriptsize,inner sep=1pt]above:$a$}]
			(a) at (-.46,0) {};
			\node[dot] (a1) at (-.79,-.61) {};
			\node[dot] (a2) at (-1.68,0) {};
			
			\node[dot,label={[font=\scriptsize,inner sep=1pt]below:$b$}]
			(b) at (.46,0) {};
			\node[dot] (b1) at (.79,.61) {};
			\node[dot] (b2) at (1.68,0) {};
			
			\FigTwoCycle{a}{a1}{a2}
			\FigTwoCycle{b}{b1}{b2}
			\draw[base] (a)--(b);
			
			\foreach \z in {a2,b,b1,b2}{
				\draw[pe] (p)--(\z);
			}
			\foreach \z in {a,a1,a2,b2}{
				\draw[qe] (q)--(\z);
			}
			
			\FigTwoTriangle{-2.65}{-3.45}
			\node[inner sep=0pt] at (2.18,0) {$\cdots$};
			\FigTwoTriangle{2.65}{3.45}
		\end{scope}
	\end{tikzpicture}
	\caption{The extremal graphs in
		Theorem~\ref{thm:Falpha-main}\textup{(ii)} and \textup{(iii)}.
		In each graph, the two triangles joined by the edge $ab$
		form $J$. The dots indicate additional triangle components
		of $G-\{p,q\}$, each with signature set $\{00,01,10\}$.}
	\label{fig:extremal-maximum}
\end{figure}
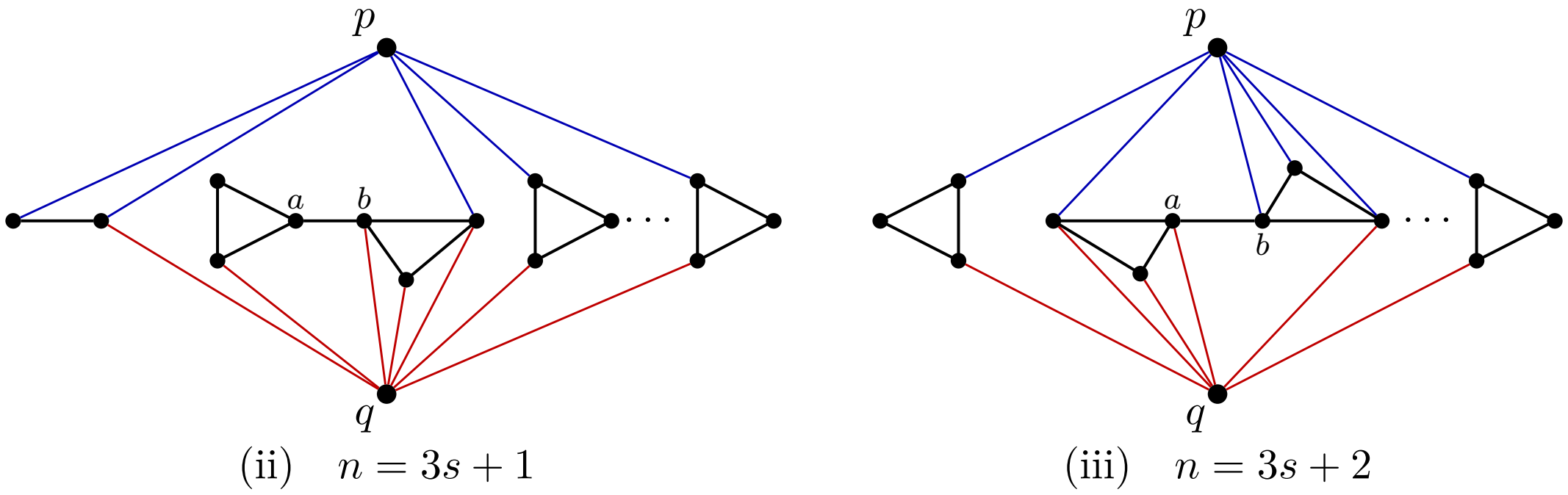

	\begin{theorem}[Maximum independent sets]\label{thm:Falpha-main}
		There exists a constant $n_1$ such that, for every $n\ge n_1$,
		\[
		F_\alpha(n)=
		\begin{cases}
			4\cdot3^{s-2}+2^{s-1}+1,&n=3s,\\
			16\cdot3^{s-3}+7\cdot2^{s-3}+2,&n=3s+1,\\
			8\cdot3^{s-2}+2^s+1,&n=3s+2.
		\end{cases}
		\]
		Moreover, a true-twin-free graph $G$ of order $n$ satisfies
		$\mis_\alpha(G)=F_\alpha(n)$ if and only if there exist two
		nonadjacent vertices $p,q\in V(G)$ such that the following
		conditions hold.
		\begin{enumerate}[label=\textup{(\roman*)}]
			\item If $n=3s$, then
			\[
			G-\{p,q\}=2K_2+(s-2)K_3.
			\]
			The two $K_2$ components have signature sets $\{01,11\}$ and
			$\{10,11\}$, and every $K_3$ component of $G-\{p,q\}$ has signature set $\{00,01,10\}$.
			
			\item If $n=3s+1$, then
			\[
			G-\{p,q\}=J+E+(s-3)K_3,\quad E\cong K_2.
			\]
			Up to automorphisms of $J$, we have
			\[
			\begin{aligned}
				(\sigma(a),\sigma(a_1),\sigma(a_2))&=(00,00,01),\\
				(\sigma(b),\sigma(b_1),\sigma(b_2))&=(01,01,11).
			\end{aligned}
			\]
			Moreover, $\sigma(E)=\{10,11\}$, and every $K_3$ component of $G-\{p,q\}$ has signature set $\{00,01,10\}$.
			
			\item If $n=3s+2$, then
			\[
			G-\{p,q\}=J+(s-2)K_3.
			\]
			Up to automorphisms of $J$, we have
			\[
			\begin{aligned}
				(\sigma(a),\sigma(a_1),\sigma(a_2))&=(01,01,11),\\
				(\sigma(b),\sigma(b_1),\sigma(b_2))&=(10,10,11).
			\end{aligned}
			\]
			Every $K_3$ component of $G-\{p,q\}$ has signature set
			$\{00,01,10\}$.
		\end{enumerate}
		The extremal graph in \textup{(i)} is the same as that in
		Theorem~\ref{thm:F-main}\textup{(i)}, while the extremal graphs
		in \textup{(ii)} and \textup{(iii)} are illustrated in
		Fig.~\ref{fig:extremal-maximum}.
	\end{theorem}

	It follows from Theorems~\ref{thm:F-main}
	and~\ref{thm:Falpha-main} that, for sufficiently large $n$,
	all extremal graphs for both problems are connected, in contrast
	to those in Theorem~\ref{thm:MM}, which are disjoint unions of
	complete graphs. Moreover, each extremal graph contains two
	vertices whose deletion leaves a graph in which all but at most
	eight vertices belong to triangle components.
	Despite this substantial change in the structure of the extremal
	graphs, we have
	\[
	F(n)=\Theta(3^{n/3}) \quad\text{and}\quad
	F_\alpha(n)=\Theta(3^{n/3}).
	\]

The rest of the paper is organized as follows.
In Section~\ref{sec:prelim}, we recall some known results
and establish lower bounds for $F(n)$ and $F_\alpha(n)$.
In Section~\ref{sec:common}, we give a common reduction
for the two problems. Finally, we prove
Theorems~\ref{thm:F-main} and~\ref{thm:Falpha-main} in
Sections~\ref{sec:maximal} and~\ref{sec:maximum}, respectively.

	
	\section{Preliminaries}\label{sec:prelim}
	
	\subsection{Auxiliary extremal results}
	
	We first recall a result of Palmer and Patk\'os which bounds
	$\mis(G)$ in terms of the maximum size of an induced triangle
	matching in $G$.
	
	\begin{theorem}[Palmer--Patk\'os~\cite{PalmerPatkos2023}]\label{thm:PP}
		Let $G$ be a graph of order $n\ge4$, and let $t$ be an integer with
		$0\le t\le n/3$. If $G$ contains no induced triangle matching of
		size $t+1$, then, with $m=n-3t$,
		\[
		\mis(G)\le
		\begin{cases}
			3^t2^{m/2},&m\text{ is even},\\
			3^{t-1}2^{(m+3)/2},&m\text{ is odd and }t>0,\\
			5\cdot2^{(n-5)/2},&m\text{ is odd and }t=0.
		\end{cases}
		\]
	\end{theorem}
	
	Jin and Li \cite{JinLi2008} determined the second largest value of $\mis(H)$ among
	all graphs $H$ of order $n$ and characterized the graphs attaining
	this value. We state their result for the two residue classes needed
	in Section~\ref{sec:maximum}.
	
	\begin{theorem}[Jin--Li~\cite{JinLi2008}]\label{thm:JL}
		Let $H$ be a graph of order $n\ge6$, where $n\equiv0$ or $2\pmod3$.
		If $\mis(H)<g(n)$, then
		\[
		\mis_\alpha(H)\le\mis(H)\le h(n):=\frac89g(n).
		\]
		For $n=3r$, equality $\mis(H)=h(n)$ holds if and only if $H$ is
		isomorphic to one of the following graphs:
		\[
		J+(r-2)K_3,\quad 3K_2+(r-2)K_3,\quad K_4+K_2+(r-2)K_3.
		\]
		For $n=3r+2$, equality $\mis(H)=h(n)$ holds if and only if $H$ is
		isomorphic to one of the following graphs:
		\[
		\begin{array}{ll}
			J+K_2+(r-2)K_3, & 4K_2+(r-2)K_3,\\
			K_4+2K_2+(r-2)K_3, & 2K_4+(r-2)K_3.
		\end{array}
		\]
		In each of these graphs, every maximal independent set is maximum.
	\end{theorem}
	
	\subsection{Notation and constructions}\label{sec:constructions}
	
	Let $p$ and $q$ be distinct vertices of a true-twin-free graph $G$.
	We use the signatures defined in~\eqref{eq:signature}. If $K$ is a
	complete component of $G-\{p,q\}$, then all vertices of $K$ have the
	same closed neighbourhood in $G-\{p,q\}$. Thus they must have
	distinct signatures in $G$. In particular, $|V(K)|\le4$, with
	equality only if all four signatures occur.
	
	We count independent sets according to which of $p$ and $q$ they
	contain. For $\mathcal A=\MIS(G)$ or $\MIS_\alpha(G)$ and
	$S\subseteq\{p,q\}$, let
	\[
	N_S(\mathcal A)=|\{I\in\mathcal A:I\cap\{p,q\}=S\}|.
	\]
	When the family is clear, we write $N_{\varnothing},N_p,N_q,N_{pq}$
	for the four counts. Thus
	\[
	|\mathcal A|=N_{\varnothing}+N_p+N_q+N_{pq}.
	\]
	
	For each triangle component $T$ of $G-\{p,q\}$, let $a_T$ and $b_T$
	denote the numbers of vertices of $T$ nonadjacent to $p$ and $q$,
	respectively, and let $c_T$ denote the number nonadjacent to both.
	The following table lists all possibilities.
	\[
	\begin{array}{c|ccc}
		\sigma(T)&a_T&b_T&c_T\\ \hline
		\{00,01,10\}&2&2&1\\
		\{00,01,11\}&2&1&1\\
		\{00,10,11\}&1&2&1\\
		\{01,10,11\}&1&1&0
	\end{array}
	\]
	Throughout the paper, the products
	\[
	P=\prod_T a_T,\qquad Q=\prod_T b_T,\qquad Z=\prod_T c_T
	\]
	are taken over the triangle components of $G-\{p,q\}$. In particular,
	if there are $t$ such components, then $P,Q\le2^t$, with equality
	in both bounds precisely when $\sigma(T)=\{00,01,10\}$ for every $T$.
	
	We next count the maximal independent sets in the graphs described
	in Theorem~\ref{thm:F-main} and the maximum independent sets in those
	described in Theorem~\ref{thm:Falpha-main}. These counts give lower
	bounds for $F(n)$ and $F_\alpha(n)$ and verify that every graph in
	the two characterizations attains the stated value.
	
	\begin{lemma}\label{prop:maximal-lower}
		For sufficiently large $s$, every graph $G$ of order $n$ constructed
		as in Theorem~\ref{thm:F-main} is true-twin-free and satisfies
		\[
		\mis(G)=
		\begin{cases}
			4\cdot3^{s-2}+2^{s-1}+1,&n=3s,\\
			2\cdot3^{s-1}+2^{s-1},&n=3s+1,\\
			3^s+1,&n=3s+2.
		\end{cases}
		\]
Here, in the construction described in
Theorem~\ref{thm:F-main}\textup{(iii)}, the three vertices
of each triangle of $G-\{p,q\}$ are assigned distinct signatures.
	\end{lemma}
	
	\begin{proof}
	We first show that $G$ is true-twin-free. Since the three vertices
	of each triangle component of $G-\{p,q\}$ have distinct signatures,
	both $p$ and $q$ have a neighbour in each such triangle and
	$N_G[p]\ne N_G[q]$. For sufficiently large $s$, both $p$ and $q$
	have degree greater than $4$, whereas every other vertex has
	degree at most $4$. Moreover, any two vertices in the same
	component of $G-\{p,q\}$ have distinct signatures, and vertices
	in different components are nonadjacent. Hence $G$ is true-twin-free.
	
	We now count the maximal independent sets of $G$ according to
	whether they contain $p$ or $q$. Let $I$ be a maximal independent
	set of $G$ and put $S=I\cap\{p,q\}$. Since every component of
	$G-\{p,q\}$ is complete, $I$ contains exactly one vertex from
	each component having a vertex with no neighbour in $S$, and
	no vertex from any other component. Furthermore, if $p\notin I$,
	then $p$ must have a neighbour in $I$. The same holds for $q$.
		
	Suppose first that $n=3s$ and put $t=s-2$. Let $E_1$ and $E_2$
	be the two $K_2$ components of $G-\{p,q\}$ with signature sets
	$\{01,11\}$ and $\{10,11\}$, respectively.
	If $S=\varnothing$, then $I$ contains one vertex from each
	component of $G-\{p,q\}$. Since $q$ is adjacent to both vertices
	of $E_1$ and $p$ is adjacent to both vertices of $E_2$, every
	such choice gives a maximal independent set of $G$. Hence
	$N_{\varnothing}=4\cdot3^t$.
	If $S=\{p\}$, then $I$ contains the vertex of signature $01$
	in $E_1$ and no vertex of $E_2$. In each triangle, either of
	the two vertices nonadjacent to $p$ can be chosen. Thus
	$N_p=2^t$ and, by symmetry, $N_q=2^t$.
	If $S=\{p,q\}$, then $I$ consists of $p$, $q$ and the unique
	vertex of signature $00$ in each triangle. Hence $N_{pq}=1$.
	Consequently,
	\[
	\mis(G)=4\cdot3^t+2^{t+1}+1
	=4\cdot3^{s-2}+2^{s-1}+1.
	\]
	Note that $|I|=t+2$ in all four cases. Thus every maximal
	independent set of $G$ is maximum.
	
	Next suppose that $n=3s+1$ and put $t=s-1$. By the signature
	sets of the triangle components, we have $Q=2^t$ and $Z=1$.
	Let $E$ be the $K_2$ component of $G-\{p,q\}$. Recall that
	$\sigma(E)=\{01,11\}$.
	If $S=\varnothing$, there are $2\cdot3^t$ ways to choose one
	vertex from each component of $G-\{p,q\}$. Every such choice
	contains a neighbour of $q$, whereas exactly $P$ of them contain
	no neighbour of $p$, since only one vertex of $E$ is nonadjacent
	to $p$. Hence $N_{\varnothing}=2\cdot3^t-P$.
	Adding $p$ to each of these $P$ independent sets gives all
	maximal independent sets of $G$ containing $p$ but not $q$.
	Thus $N_p=P$.
	
	If $S=\{q\}$, then $I$ contains no vertex of $E$, and there
	are $Q$ ways to choose one vertex nonadjacent to $q$ from
	each triangle. If $pq\in E(G)$, every such choice, together
	with $q$, gives a maximal independent set of $G$. Hence
	$N_q=Q$ and $N_{pq}=0$.
	If $pq\notin E(G)$, then exactly one of these $Q$ choices
	contains no neighbour of $p$, namely, the choice of the vertex
	of signature $00$ in each triangle. Hence $N_q=Q-1$ and
	$N_{pq}=1$. In either case,
	\[
	\mis(G)=2\cdot3^t+Q
	=2\cdot3^{s-1}+2^{s-1}.
	\]
	
	Finally, suppose that $n=3s+2$. We first count the maximal
	independent sets of $G$ under the sole assumption that the
	three vertices of each triangle of $G-\{p,q\}$ have distinct
	signatures.
	If $S=\varnothing$, there are $3^s$ ways to choose one vertex
	from each triangle. Among them, exactly $P$ contain no neighbour of $p$, exactly
	$Q$ contain no neighbour of $q$, and exactly $Z$ contain
	no neighbour of either $p$ or $q$. By the inclusion-exclusion
	principle,
	\[
	N_{\varnothing}=3^s-P-Q+Z.
	\]
	
	If $pq\in E(G)$, then every independent set containing $p$
	already contains a neighbour of $q$, and vice versa. Hence
	\[
	N_p=P,\qquad N_q=Q,\qquad N_{pq}=0.
	\]
	Suppose that $pq\notin E(G)$. Of the $P$ ways to choose one
	vertex nonadjacent to $p$ from each triangle, exactly $Z$
	contain no neighbour of $q$. Thus $N_p=P-Z$ and, by symmetry,
	$N_q=Q-Z$. Moreover, the unique maximal independent set
	containing both $p$ and $q$ consists of $p$, $q$ and all
	vertices of signature $00$. Hence $N_{pq}=1$.
	It follows that
	\begin{equation}\label{eq:triangles-only}
		\mis(G)=
		\begin{cases}
			3^s+Z,&pq\in E(G),\\
			3^s+1-Z,&pq\notin E(G).
		\end{cases}
	\end{equation}
	By the conditions in Theorem~\ref{thm:F-main}\textup{(iii)},
	we have $Z=1$ if $pq\in E(G)$ and $Z=0$ otherwise. Therefore, in either
	case, $\mis(G)=3^s+1$.
	\end{proof}

	For the graphs in Theorem~\ref{thm:Falpha-main}, the preceding proof
	already gives the count when $n=3s$. In the other two cases we must
	also account for the edge joining the two triangles of $J$.
	
		\begin{lemma}\label{prop:maximum-lower}
		For sufficiently large $s$, every graph $G$ of order $n$ constructed
		as in Theorem~\ref{thm:Falpha-main} is true-twin-free and satisfies
		\[
		\mis_\alpha(G)=
		\begin{cases}
			4\cdot3^{s-2}+2^{s-1}+1,&n=3s,\\
			16\cdot3^{s-3}+7\cdot2^{s-3}+2,&n=3s+1,\\
			8\cdot3^{s-2}+2^s+1,&n=3s+2.
		\end{cases}
		\]
	\end{lemma}
	
\begin{proof}
	If $n=3s$, the graph $G$ is the same as that in
	Theorem~\ref{thm:F-main}\textup{(i)}. As shown in the proof of
	Lemma~\ref{prop:maximal-lower}, every maximal independent set
	of $G$ is maximum. Hence
	\[
	\mis_\alpha(G)=\mis(G)=4\cdot3^{s-2}+2^{s-1}+1.
	\]
	
	We now consider the remaining two cases. We first show that
	$G$ is true-twin-free. The only pairs of true twins in $J$ are $\{a_1,a_2\}$ and
	$\{b_1,b_2\}$. Since the two vertices in each pair have
	distinct signatures, they are no longer true twins in $G$.
	The same argument as in the proof of
	Lemma~\ref{prop:maximal-lower} now shows that $G$ is
	true-twin-free for sufficiently large $s$.
	
	Let $I$ be a maximum independent set of $G$ and put
	$S=I\cap\{p,q\}$. Since each triangle component of
	$G-\{p,q\}$ has signature set $\{00,01,10\}$, $I$ contains
	exactly one vertex from each such component. There are three
	choices for this vertex if $S=\varnothing$, two if $|S|=1$,
	and one if $S=\{p,q\}$.
	
	Suppose first that $n=3s+1$ and put $t=s-3$. Then
	\[
	G-\{p,q\}=J+E+tK_3,\qquad E\cong K_2.
	\]
	Since $p$ is adjacent to both vertices of $E$ and $q$ is
	adjacent to all three vertices of $B$, each of
	$V(A)$, $V(B)\cup\{q\}$ and $V(E)\cup\{p\}$ induces a
	complete subgraph of $G$. Hence $\alpha(G)\le t+3$.
	On the other hand, $\alpha(G-\{p,q\})=t+3$. Thus
	$\alpha(G)=t+3$.
	
	If $S=\varnothing$, then $I$ contains one vertex from each
	of $A$, $B$ and $E$. Since $ab$ is the only edge between
	$A$ and $B$, there are $3^2-1=8$ maximum independent sets
	of $J$. Hence $N_{\varnothing}=16\cdot3^t$.
	
	If $S=\{p\}$, then $I$ contains no vertex of $E$ and exactly
	one vertex from each of $A$ and $B$. Since $b_2$ is the only neighbour of $p$ in $J$, there are
	$3\cdot2-1=5$ ways to choose two nonadjacent vertices
	from $J-b_2$. Thus
	$N_p=5\cdot2^t$.
	
	If $S=\{q\}$, then $I$ contains no vertex of $B$. Moreover,
	$I$ contains either $a$ or $a_1$ and the unique vertex of
	$E$ nonadjacent to $q$. Hence $N_q=2\cdot2^t$.
	
	If $S=\{p,q\}$, then $a$ and $a_1$ are the only vertices
	of $J+E$ nonadjacent to both $p$ and $q$. Since $a$ and
	$a_1$ are adjacent, $I$ contains exactly one of them.
	Thus $N_{pq}=2$. Consequently,
	\[
		\mis_\alpha(G)
		=16\cdot3^t+5\cdot2^t+2\cdot2^t+2
		=16\cdot3^{s-3}+7\cdot2^{s-3}+2.
	\]
	
	Finally, suppose that $n=3s+2$ and put $t=s-2$. Then
	$
	G-\{p,q\}=J+tK_3.
	$
	Since both $V(A)\cup\{q\}$ and $V(B)\cup\{p\}$ induce
	complete subgraphs of $G$, we have $\alpha(G)\le t+2$.
	On the other hand, $\alpha(G-\{p,q\})=t+2$. Thus
	$\alpha(G)=t+2$.
		
	If $S=\varnothing$, then $N_{\varnothing}=8\cdot3^t$,
	since $\mis_\alpha(J)=8$.
	If $S=\{p\}$, then $I$ contains either $a$ or $a_1$,
	as these are the only vertices of $J$ nonadjacent to $p$.
	Thus $N_p=2\cdot2^t$ and, by symmetry, $N_q=2\cdot2^t$.
	If $S=\{p,q\}$, then $I$ contains no vertex of $J$. Hence $N_{pq}=1$. Consequently,
	\[
	\mis_\alpha(G)
	=8\cdot3^t+4\cdot2^t+1
	=8\cdot3^{s-2}+2^s+1.
	\]
	The proof of Lemma \ref{prop:maximum-lower} is complete.
\end{proof}
	
	The constructions in Lemmas~\ref{prop:maximal-lower}
	and~\ref{prop:maximum-lower} exist for every sufficiently large
	order. In particular, there is a constant $c_0>0$ such that, for
	all sufficiently large $n$,
	\begin{equation}\label{eq:common-lower}
		F(n)\ge c_0 3^{n/3},\qquad F_\alpha(n)\ge c_0 3^{n/3}.
	\end{equation}

	
\section{A common reduction}\label{sec:common}

In this section, we establish some structural properties of
true-twin-free graphs with a large number of maximal independent
sets, which will be used in the proofs of
Theorems~\ref{thm:F-main} and~\ref{thm:Falpha-main}.

Throughout this section, let $(G_i)$ be a sequence of
true-twin-free graphs with $n_i:=|V(G_i)|\to\infty$.
We assume that there exists a constant $c_0>0$ such that
\begin{equation}\label{eq:common-growth}
	\mis(G_i)\ge c_0 3^{n_i/3}
\end{equation}
for all $i$.
Note that, by~\eqref{eq:common-lower} and the fact that
$\mis_\alpha(G)\le\mis(G)$ for every graph $G$, this assumption
is satisfied by any sequence of extremal graphs for either
of the two problems, provided that all $n_i$ are sufficiently
large.

The following lemma shows that a maximum induced triangle matching
in $G_i$ covers all but a bounded number of vertices.

\begin{lemma}\label{lem:bounded-remainder}
	Let $t_i$ be the maximum size of an induced triangle matching
	in $G_i$. Then $m_i:=n_i-3t_i=O(1)$.
\end{lemma}

\begin{proof}
	Since $2^{3/2}<3$ and $5<2^{5/2}$,
	Theorem~\ref{thm:PP} gives
	\[
	\mis(G_i)\le 3^{t_i}2^{m_i/2}
	=3^{n_i/3}\left(\frac{\sqrt{2}}{3^{1/3}}\right)^{m_i}
	\]
	for all sufficiently large $i$.
	Together with~\eqref{eq:common-growth}, this yields
	\[
	c_0\le\left(\frac{\sqrt{2}}{3^{1/3}}\right)^{m_i}.
	\]
	Since $\sqrt{2}<3^{1/3}$, we obtain $m_i=O(1)$.
\end{proof}

We next consider the adjacencies between the triangles of a
maximum induced triangle matching and the remaining vertices
of $G_i$. The following structural lemma applies to extremal
graphs for both the maximal and maximum independent set problems.

\begin{lemma}\label{lem:fixed-part}

After passing to a subsequence and retaining the same notation,
we may assume that each $G_i$
	contains a fixed graph $C$ as an induced subgraph and that
	\[
	G_i-V(C)=T_{i,1}+\cdots+T_{i,k_i}\cong k_iK_3,
	\qquad k_i\to\infty.
	\]
	Moreover, there exists a fixed set $U\subseteq V(C)$ with
	$|U|\ge2$ such that, writing $D=C-U$, the following hold.
	\begin{enumerate}[label=\textup{(\roman*)}]
		\item There are no edges between $D$ and $G_i-V(C)$.
		\item For every $u\in U$,
		\[
		k_u(i):=
		\bigl|\{j:N_{G_i}(u)\cap V(T_{i,j})\ne\varnothing\}\bigr|
		\longrightarrow\infty.
		\]
	\end{enumerate}
\end{lemma}

\begin{proof}
	Let $M_i$ be a maximum induced triangle matching in $G_i$.
	By Lemma~\ref{lem:bounded-remainder}, the order of
	$G_i-V(M_i)$ is bounded. Thus, up to isomorphism, there are
	only finitely many possibilities for $G_i-V(M_i)$.
	By passing to a subsequence and relabelling the vertices,
	we may assume that $G_i-V(M_i)=R$ for some fixed graph $R$.
	
	For each $v\in V(R)$, let $d_v(i)$ denote the number of
	triangles of $M_i$ containing a neighbour of $v$.
	Since $R$ is fixed, by successively passing to subsequences,
	we may assume that, for each $v\in V(R)$, the sequence
	$(d_v(i))$ is either bounded or tends to infinity.
	Let
	\[
	U=\{v\in V(R):d_v(i)\to\infty\}.
	\]
	
	Let $\mathcal T_i$ be the set of all triangles of $M_i$ that
	are joined by an edge to some vertex of $V(R)\setminus U$.
	By the definition of $U$, we have
	\[
	|\mathcal T_i|\le
	\sum_{v\in V(R)\setminus U}d_v(i)=O(1).
	\]
	Let $C_i$ be the subgraph of $G_i$ induced by $V(R)$ and
	the vertices of the triangles in $\mathcal T_i$. Then
	$|V(C_i)|=|V(R)|+3|\mathcal T_i|=O(1)$.
	As before, by passing to a further subsequence and
	relabelling the vertices outside $R$, we may assume that
	$C_i=C$ for some fixed graph $C$.
	
	Denote the remaining triangles of $M_i$ by
	$T_{i,1},\ldots,T_{i,k_i}$. Then
	\[
	G_i-V(C)=T_{i,1}+\cdots+T_{i,k_i}\cong k_iK_3,
	\]
	where $3k_i=n_i-|V(C)|\to\infty$.
	By the definition of $\mathcal T_i$, no vertex of
	$V(R)\setminus U$ has a neighbour in any of these triangles.
	Hence there are
	no edges between $C-U$ and $G_i-V(C)$.
	Moreover, for every $u\in U$, we have
	\[
	k_u(i)\ge d_u(i)-|\mathcal T_i|\to\infty.
	\]
	
	Finally, the three vertices of each $T_{i,j}$ have
	distinct neighbourhoods in $U$, since otherwise two of them
	would be true twins in $G_i$. Thus $2^{|U|}\ge3$, which
	implies that $|U|\ge2$.
\end{proof}
By Lemma~\ref{lem:fixed-part}, we have
\[
G_i-U=D+k_iK_3.
\]
Consequently,
\[
\mis(G_i-U)=\mis(D)3^{k_i}
\quad\text{and}\quad
\mis_\alpha(G_i-U)=\mis_\alpha(D)3^{k_i}.
\]
The following proposition gives asymptotic estimates for
$\mis(G_i)$ and $\mis_\alpha(G_i)$ in terms of
$\mis(D)$ and $\mis_\alpha(D)$, respectively.

\begin{proposition}\label{prop:leading-term}
	With the notation of Lemma~\ref{lem:fixed-part}, the following
	hold.
	\begin{enumerate}[label=\textup{(\roman*)}]
		\item We have
		\[
		\mis(G_i)=\mis(D)3^{k_i}+o(3^{k_i}).
		\]
		\item If, in addition, $\mis_\alpha(G_i)\ge c_0 3^{n_i/3}$
		for all $i$, then $\alpha(G_i)=k_i+\alpha(D)$ for all
		sufficiently large $i$, and
		\[
		\mis_\alpha(G_i)=\mis_\alpha(D)3^{k_i}+o(3^{k_i}).
		\]
	\end{enumerate}
\end{proposition}

\begin{proof}
	We first show that the number of maximal independent sets
	of $G_i$ containing at least one vertex of $U$ is $o(3^{k_i})$.
	
Let $I$ be such a maximal independent set. Fix
$S=I\cap V(C)$ and let $u\in S\cap U$.
By the maximality of $I$, there are at most two choices for
$I\cap V(T_{i,j})$ if $T_{i,j}$ contains a neighbour of $u$,
and at most three otherwise.
Hence, for fixed $S$, the number of such maximal independent
sets is at most
\[
2^{k_u(i)}3^{k_i-k_u(i)}
=3^{k_i}\left(\frac23\right)^{k_u(i)}
=o(3^{k_i}),
\]
since $k_u(i)\to\infty$ by
Lemma~\ref{lem:fixed-part}\textup{(ii)}.
The assertion follows since $C$ is fixed and hence there
are only finitely many possibilities for $S$.
	
To prove \textup{(i)}, note that every maximal independent set
of $G_i$ disjoint from $U$ is maximal in $G_i-U$. Thus, by the
preceding assertion,
\[
\mis(G_i-U)\le\mis(G_i)
\le\mis(G_i-U)+o(3^{k_i}).
\]
Since $G_i-U=D+k_iK_3$, it follows that
$
\mis(G_i)=\mis(D)3^{k_i}+o(3^{k_i}).
$
	
To prove \textup{(ii)}, recall that every maximum independent
set is maximal. Thus, by the preceding assertion, the number
of maximum independent sets of $G_i$ containing at least one
vertex of $U$ is $o(3^{k_i})$. On the other hand, by assumption,
\[
\mis_\alpha(G_i)\ge c_0 3^{n_i/3}
=c_0 3^{|V(C)|/3}3^{k_i}.
\]
Since $C$ is fixed, it follows that, for all sufficiently large
$i$, there exists a maximum independent set of $G_i$ disjoint
from $U$. Hence
\[
\alpha(G_i)=\alpha(G_i-U)=\alpha(D)+k_i.
\]
Consequently, the maximum independent sets of $G_i$ disjoint
from $U$ are precisely the maximum independent sets of $G_i-U$.
Therefore,
\[
\mis_\alpha(G_i)=\mis_\alpha(G_i-U)+o(3^{k_i})
=\mis_\alpha(D)3^{k_i}+o(3^{k_i}).
\]
The proof of Proposition \ref{prop:leading-term} is complete.
\end{proof}

	\section{Maximal independent sets}\label{sec:maximal}
	
	We first show that deleting two vertices from an extremal graph
	leaves a graph attaining the bound in Theorem~\ref{thm:MM}.
	We then determine how these two vertices are joined to the
	components of the resulting graph.
	
	\begin{proof}[Proof of Theorem~\ref{thm:F-main}]
		By Lemma~\ref{prop:maximal-lower}, it suffices to show that, for
		all sufficiently large $n$, every graph attaining $F(n)$ has the
		structure described in the theorem. Suppose otherwise. Then there
		is a sequence of true-twin-free graphs $G_i$ of strictly increasing
		orders $n_i$ such that $\mis(G_i)=F(n_i)$ and none of the $G_i$
		has the prescribed structure.
		
		By~\eqref{eq:common-lower}, we may apply
		Lemma~\ref{lem:fixed-part}. Passing to a subsequence and using
		the notation of that lemma, we have
		\[
		H_i:=G_i-U=D+k_iK_3,\qquad n_i=|V(C)|+3k_i,\qquad k_i\to\infty.
		\]
		Since $\mis(H_i)=\mis(D)3^{k_i}$,
		Proposition~\ref{prop:leading-term}\textup{(i)} gives
		\[
		F(n_i)=\mis(H_i)+o(3^{k_i}).
		\]
		
		\begin{claim}\label{cl:maximal-reduction}
			We have $|U|=2$ and $\mis(H_i)=g(n_i-2)$ for all sufficiently
			large $i$.
		\end{claim}
		
		\begin{proof}
			By Lemma~\ref{prop:maximal-lower} and Theorem~\ref{thm:MM},
			\[
			g(n_i-2)\le F(n_i)=\mis(H_i)+o(3^{k_i})
			\le g(n_i-|U|)+o(3^{k_i}).
			\]
			If $|U|\ge3$, then
			$g(n_i-|U|)\le g(n_i-3)\le\frac34g(n_i-2)$.
			This is impossible since $g(n_i-2)=\Theta(3^{k_i})$.
			Thus $|U|=2$ by Lemma~\ref{lem:fixed-part}.
			
		Since $H_i=D+k_iK_3$, we have
		$\mis(H_i)=\mis(D)3^{k_i}$. Moreover, since
		$n_i-2=|V(D)|+3k_i$ and $D$ is fixed, the formula
		for $g$ gives $g(n_i-2)=\gamma 3^{k_i}$ for some
		constant $\gamma>0$ independent of $i$.
		It follows that
		\[
		\gamma 3^{k_i}\le F(n_i)
		=\mis(D)3^{k_i}+o(3^{k_i})
		\le\gamma 3^{k_i}+o(3^{k_i}).
		\]
		Dividing by $3^{k_i}$ and letting $i\to\infty$, we obtain
		$\mis(D)=\gamma$. Hence $\mis(H_i)=g(n_i-2)$,
		as desired.
		\end{proof}
		
		Write $U=\{p,q\}$. Fix a sufficiently large $i$ and put
		$G=G_i$, $H=H_i$ and $n=n_i$. By Claim~\ref{cl:maximal-reduction}
		and Theorem~\ref{thm:MM}, every component of $H$ is complete.
		In particular, the vertices of each component have distinct
		signatures. We use $P,Q,Z$ as in Section~\ref{sec:constructions}.
		
		\medskip
		\noindent\textbf{Case 1.} $n=3s+2$.
		
		Here $H=sK_3$. By Lemma~\ref{prop:maximal-lower}
		and~\eqref{eq:triangles-only},
		\[
		3^s+1\le\mis(G)=
		\begin{cases}
			3^s+Z,&pq\in E(G),\\
			3^s+1-Z,&pq\notin E(G).
		\end{cases}
		\]
		Thus $Z=1$ if $pq\in E(G)$ and $Z=0$ otherwise. Since $Z=1$ precisely when every triangle contains a vertex
		of signature $00$, we obtain exactly the graphs described in
		Theorem~\ref{thm:F-main}\textup{(iii)}, a contradiction.
		
	For the remaining two cases, we first bound the number of maximal
	independent sets of $G$ meeting every component of $H$.
	There are $\mis(H)$ ways to choose one vertex from each component
	of $H$. Each such set $S$ can be extended to a maximal independent
	set of $G$ in exactly one way, except when $pq\in E(G)$ and
	neither $p$ nor $q$ has a neighbour in $S$. In this case, there
	are exactly two extensions, obtained by adding either $p$ or $q$
	to $S$. Since each component of $H$ contains at most one vertex
	of signature $00$, this can occur for at most one choice of $S$.
		
		For $x\in\{p,q\}$, let $M_x$ count the maximal independent sets
		of $G$ that contain $x$ but not the other vertex of $\{p,q\}$
		and are disjoint from some component of $H$. Such a set is
		disjoint from a component precisely when $x$ is adjacent to all
		its vertices. By the table in Section~\ref{sec:constructions},
		each triangle has a vertex nonadjacent to $x$. The same holds
		for a $K_4$, since all four signatures occur. Hence only a $K_2$
		component can be disjoint from such a set.
		
		If $pq\notin E(G)$, the unique maximal independent set containing
		both $p$ and $q$ consists of $p,q$ and all vertices of signature
		$00$. Thus, apart from the sets counted by $M_p$ and $M_q$, we
		obtain at most one additional set beyond the $\mis(H)$ choices,
		whether or not $pq$ is an edge. Hence
		\begin{equation}\label{eq:maximal-count}
			\mis(G)\le\mis(H)+M_p+M_q+1.
		\end{equation}
		
		\medskip
		\noindent\textbf{Case 2.} $n=3s+1$.
		
		Here $H=E+tK_3$, where $E\cong K_2$ and $t=s-1$.
		By Lemma~\ref{prop:maximal-lower} and~\eqref{eq:maximal-count},
		\[
		2\cdot3^t+2^t\le\mis(G)\le2\cdot3^t+M_p+M_q+1.
		\]
		Thus at least one of $p,q$, say $q$, is adjacent to both
		endpoints of $E$. Their signatures are distinct, so
		$\sigma(E)=\{01,11\}$ and $M_p=0$. Each set counted by $M_q$
		contains one vertex nonadjacent to $q$ from each triangle.
		Hence $2^t-1\le M_q\le Q$.
		
		Since each factor of $Q$ is $1$ or $2$, we have either $Q=2^t$
		or $Q\le2^{t-1}$. Thus $Q=2^t$, and every triangle has signature
		set $\{00,01,10\}$ or $\{00,10,11\}$. This is precisely the
		structure in Theorem~\ref{thm:F-main}\textup{(ii)}, again a
		contradiction.
		
		\medskip
		\noindent\textbf{Case 3.} $n=3s$.
		
	Put $t=s-2$. By Theorem~\ref{thm:MM}, either $H=K_4+tK_3$
	or $H=2K_2+tK_3$. In either case, $\mis(H)=4\cdot3^t$.
	By Lemma~\ref{prop:maximal-lower} and~\eqref{eq:maximal-count},
	we have
	\[
	4\cdot3^t+2^{t+1}+1\le\mis(G)
	\le4\cdot3^t+M_p+M_q+1.
	\]
	Hence $M_p+M_q\ge2^{t+1}$. In particular, $H$ must have
	a $K_2$ component. Thus $H=2K_2+tK_3$. Denote the two
	$K_2$ components by $E_1$ and $E_2$.
		
		Suppose first that $M_p,M_q>0$. Each of $p,q$ is adjacent to
		both endpoints of some $E_j$. They cannot both be adjacent to
		both endpoints of the same $E_j$, since these endpoints would
		be true twins. Thus, after relabelling,
		\[
		\sigma(E_1)=\{01,11\},\qquad \sigma(E_2)=\{10,11\}.
		\]
		A set counted by $M_p$ contains the vertex of signature $01$
		in $E_1$ and no vertex of $E_2$. Hence $M_p\le P$ and similarly
		$M_q\le Q$. It follows that
		\[
		2^{t+1}\le M_p+M_q\le P+Q\le2^{t+1}.
		\]
		Thus $P=Q=2^t$, so every triangle has signature set
		$\{00,01,10\}$. Since both endpoints of $E_1$ are adjacent to $q$ and both
		endpoints of $E_2$ are adjacent to $p$, every maximal independent
		set of $H$ is also maximal in $G$. Thus equality
		in~\eqref{eq:maximal-count} requires the existence of a maximal
		independent set containing both $p$ and $q$. Hence
		$pq\notin E(G)$. This gives precisely the graph described in
		Theorem~\ref{thm:F-main}\textup{(i)}, a contradiction.
		
		It remains to consider the case where, by symmetry, $M_q=0$.
		Then $M_p\ge2^{t+1}$. We may assume that $p$ is adjacent to
		both endpoints of $E_1$. For a maximal independent set $I$ counted by $M_p$, there
		are at most two choices for $I\cap V(E_2)$ and at most
		$P$ ways to choose one vertex from each triangle. Thus
		\[
		2^{t+1}\le M_p\le2P\le2^{t+1}.
		\]
		Equality requires that $p$ be adjacent to neither endpoint of
		$E_2$ and that $P=2^t$. Hence $\sigma(E_1)=\{10,11\}$,
		$\sigma(E_2)=\{00,01\}$, and every triangle contains a vertex
		of signature $00$.
		
	Since both endpoints of $E_1$ are adjacent to $p$, every
	maximal independent set of $H$ contains a neighbour of $p$.
	Thus each such set can be extended to a maximal independent
	set of $G$ in exactly one way. Hence equality
	in~\eqref{eq:maximal-count} requires $pq\notin E(G)$.
	
	Now let $I$ consist of $p$ and the vertex of signature $00$
	from $E_2$ and from each triangle component of $H$.
	Since no vertex of $I$ is adjacent to $q$, the set
	$I\cup\{q\}$ is independent. Thus $I$ is not maximal in $G$,
	and consequently $M_p\le 2P-1$, contradicting $M_p=2P$.
	\end{proof}


	\section{Maximum independent sets}\label{sec:maximum}
	
	When $n\equiv1$ or $2\pmod3$, we show that an extremal graph
	$G$ has two vertices $p,q$ such that $H=G-\{p,q\}$ satisfies
	$\alpha(H)=\alpha(G)$. We use this equality to rule out
	$\mis(H)=g(n-2)$ and then show that $\mis(H)=h(n-2)$.
	
	\begin{proof}[Proof of Theorem~\ref{thm:Falpha-main}]
		Suppose first that $n=3s$. By Theorem~\ref{thm:F-main} and
		Lemma~\ref{prop:maximum-lower}, for all sufficiently large $s$,
		\[
		4\cdot3^{s-2}+2^{s-1}+1\le F_\alpha(3s)\le F(3s)
		=4\cdot3^{s-2}+2^{s-1}+1.
		\]
		If $\mis_\alpha(G)=F_\alpha(3s)$ for a true-twin-free graph $G$
		of order $3s$, then $\mis(G)=F(3s)$ as well. Conversely, every
		graph attaining $F(3s)$ attains $F_\alpha(3s)$ by the proof of
		Lemma~\ref{prop:maximal-lower}. This proves part~\textup{(i)}.
		
		Suppose now that the theorem fails for infinitely many orders
		congruent to $1$ or $2$ modulo $3$. By Lemma~\ref{prop:maximum-lower},
		there is a sequence of true-twin-free graphs $G_i$ of strictly
		increasing orders $n_i$ in these two residue classes such that
		$\mis_\alpha(G_i)=F_\alpha(n_i)$ and none of the $G_i$ has the
		prescribed structure.
		
		Since $\mis(G_i)\ge\mis_\alpha(G_i)\ge c_0 3^{n_i/3}$
		by~\eqref{eq:common-lower}, we may apply both
		Lemma~\ref{lem:fixed-part} and
		Proposition~\ref{prop:leading-term}\textup{(ii)}.
		Passing to a subsequence as before, we have
		\[
		H_i:=G_i-U=D+k_iK_3,\qquad n_i=|V(C)|+3k_i,\qquad k_i\to\infty.
		\]
		In particular, all $n_i$ are in the same residue class modulo $3$.
		For all sufficiently large $i$,
		\[
		\alpha(G_i)=\alpha(H_i)=\alpha(D)+k_i,\qquad
		F_\alpha(n_i)=\mis_\alpha(H_i)+o(3^{k_i}).
		\]
		
		\begin{claim}\label{cl:maximum-reduction}
			We have $|U|=2$. For all sufficiently large $i$, every maximum
			independent set of $H_i$ contains a neighbour of each vertex of $U$.
		\end{claim}
		
		\begin{proof}
		If $|U|\ge3$, then Theorem~\ref{thm:MM} gives
		$\mis_\alpha(H_i)\le\mis(H_i)\le g(n_i-3)$.
		On the other hand, Lemma~\ref{prop:maximum-lower} gives
		$F_\alpha(n_i)\ge\frac43g(n_i-3)$ in both residue classes.
		Consequently,
		\[
		\frac43g(n_i-3)\le F_\alpha(n_i)
		\le g(n_i-3)+o(3^{k_i}),
		\]
		which is impossible since $g(n_i-3)=\Theta(3^{k_i})$.
			Thus $|U|=2$. The second assertion follows from
			$\alpha(G_i)=\alpha(H_i)$, since otherwise we could add a vertex
			of $U$ to a maximum independent set of $H_i$.
		\end{proof}
		
		Write $U=\{p,q\}$. We now determine $\mis_\alpha(H_i)$.
		
	\begin{claim}\label{cl:second-layer}
		For all sufficiently large $i$,
		$\mis_\alpha(H_i)=\mis(H_i)=h(n_i-2)$.
	\end{claim}
	
	\begin{proof}
		Suppose that $\mis(H_i)=g(n_i-2)$ for some sufficiently
		large $i$. By Theorem~\ref{thm:MM}, $H_i$ consists of
		triangle components and at most one $K_2$ component.
		Since the three vertices of each triangle component have
		distinct signatures, at least one of them is nonadjacent
		to $p$ and at least one is nonadjacent to $q$.
		
		Suppose that every component of $H_i$ contains a vertex
		nonadjacent to $p$. Choosing one such vertex from each
		component gives a maximum independent set of $H_i$
		containing no neighbour of $p$, contrary to
		Claim~\ref{cl:maximum-reduction}. Thus $H_i$ must contain
		a $K_2$ component, and $p$ must be adjacent to both its
		endpoints. By symmetry, $q$ is also adjacent to both
		endpoints. Hence the two endpoints are true twins in
		$G_i$, a contradiction.
		
		Therefore, $\mis(H_i)<g(n_i-2)$. By Theorem~\ref{thm:JL},
		\[
		\mis_\alpha(H_i)\le\mis(H_i)\le h(n_i-2).
		\]
		On the other hand, Lemma~\ref{prop:maximum-lower} gives
		$F_\alpha(n_i)\ge h(n_i-2)$ in both residue classes.
		
		Since $H_i=D+k_iK_3$, we have
		$\mis_\alpha(H_i)=\mis_\alpha(D)3^{k_i}$.
		Moreover, since $n_i-2=|V(D)|+3k_i$ and $D$ is fixed,
		the formula for $h$ gives $h(n_i-2)=\gamma 3^{k_i}$
		for some constant $\gamma>0$ independent of $i$.
		It follows from
		Proposition~\ref{prop:leading-term}\textup{(ii)} that
		\[
		\gamma 3^{k_i}\le F_\alpha(n_i)
		=\mis_\alpha(D)3^{k_i}+o(3^{k_i})
		\le\gamma 3^{k_i}+o(3^{k_i}).
		\]
		Dividing by $3^{k_i}$ and letting $i\to\infty$, we obtain
		$\mis_\alpha(D)=\gamma$. Hence
		$
		\mis_\alpha(H_i)=\mis(H_i)=h(n_i-2),
		$
		as desired.
	\end{proof}
		
		Fix a sufficiently large $i$ and write $n=n_i$, $G=G_i$ and
		$H=H_i$. By Claim~\ref{cl:second-layer} and Theorem~\ref{thm:JL},
		$H=R+tK_3$, where the possibilities for $R$ are as follows.
		\[
		\begin{array}{c|c|l}
			n&t&\quad R\\ \hline
			3s+2&s-2&J,\ 3K_2,\ K_4+K_2\\
			3s+1&s-3&J+K_2,\ 4K_2,\ K_4+2K_2,\ 2K_4
		\end{array}
		\]
		Throughout the rest of the proof, $T$ ranges over the $t$ triangle
		components of $H$. For $x\in\{p,q\}$ and a subgraph $L$ of $H$,
		put $Z_x(L)=V(L)\setminus N_G(x)$.
		
		For each $x\in\{p,q\}$, we have
		\[
		\alpha(R[Z_x(R)])\le\alpha(R)-1.
		\]
		Indeed, if $Z_x(R)$ contained a maximum independent set of $R$,
		we could extend it by choosing one vertex of $Z_x(T)$ from each
		triangle $T$, since $Z_x(T)\ne\varnothing$. This would give a
		maximum independent set of $H$ containing no neighbour of $x$,
		contrary to Claim~\ref{cl:maximum-reduction}.
		
		Let $w_x(R)$ be the number of independent sets of size
		$\alpha(R)-1$ in $R[Z_x(R)]$. We count the members of
		$\mathcal A=\MIS_\alpha(G)$ according to their intersection
		with $\{p,q\}$. Since $\alpha(G)=\alpha(H)=\alpha(R)+t$,
		we have $N_{\varnothing}=\mis_\alpha(R)3^t$. A set counted by $N_p$ must contain an independent set of
		size $\alpha(R)-1$ in $R[Z_p(R)]$ and one vertex from each
		$Z_p(T)$. Conversely, every such choice, together with $p$,
		gives a maximum independent set of $G$.
		Thus $N_p=w_p(R)P$ and similarly $N_q=w_q(R)Q$. Hence
		\begin{equation}\label{eq:maximum-count}
			\mis_\alpha(G)=\mis_\alpha(R)3^t+w_p(R)P+w_q(R)Q+N_{pq}.
		\end{equation}
		
A maximum independent set containing both $p$ and $q$ must
contain all vertices of signature $00$ in the triangle
components of $H$. Thus any two such maximum independent sets
can differ only in the vertices they contain in $R$.
Since $|V(R)|\le 8$, we have
$
N_{pq}\le 2^{|V(R)|}\le 2^8.
$
		
		By Claim~\ref{cl:second-layer}, the first term
		in~\eqref{eq:maximum-count} is $h(n-2)$. Subtracting this term
		from the lower bounds in Lemma~\ref{prop:maximum-lower} gives
		\begin{equation}\label{eq:seven}
			w_p(R)P+w_q(R)Q+N_{pq}\ge
			\begin{cases}
				4\cdot2^t+1,&n=3s+2,\\
				7\cdot2^t+2,&n=3s+1.
			\end{cases}
		\end{equation}
Since $P,Q\le 2^t$ and $N_{pq}\le 2^8$, it follows that,
for sufficiently large $t$,
\[
w_p(R)+w_q(R)\ge
\begin{cases}
	4,&n=3s+2,\\
	7,&n=3s+1.
\end{cases}
\]
		
We next rule out the possibility that every component of $R$
is complete.
		
		\begin{claim}\label{cl:simple-fixed-parts}
			We have $R=J$ if $n=3s+2$ and $R=J+K_2$ if $n=3s+1$.
		\end{claim}
		
		\begin{proof}
			Suppose that every component of $R$ is complete. For each
			$x\in\{p,q\}$, some component must have all its vertices adjacent
			to $x$, since otherwise $Z_x(R)$ would contain a maximum independent
			set of $R$. As each $K_4$ contains all four signatures, this
			component must be a $K_2$. No such component can have all its vertices adjacent to both $p$ and $q$,
			since its endpoints would both have signature $11$. Thus there
			are distinct $K_2$ components $E_1$ and $E_2$ with
			\[
			\sigma(E_1)=\{10,11\},\qquad \sigma(E_2)=\{01,11\}.
			\]
			This excludes $K_4+K_2$ and $2K_4$.
			
			An independent set counted by $w_p(R)$ must contain one vertex
			from every component except $E_1$, and its vertex in $E_2$ is
			uniquely determined. The analogous statement holds for $w_q(R)$
			with $E_1$ and $E_2$ interchanged. If $R=K_4+2K_2$, this gives
			$w_p(R)=w_q(R)=2$, contrary to $w_p(R)+w_q(R)\ge7$.
			
It remains to consider $R=rK_2$, where $r=3$ or $4$.
Among the remaining $r-2$ $K_2$ components, let $d_x$ count
those with neither endpoint adjacent to $x$.
Then $w_x(R)\le 2^{d_x}$.
No component is counted by both $d_p$ and $d_q$, since its
endpoints would both have signature $00$.
Thus $d_p+d_q\le r-2$ and
\[
w_p(R)+w_q(R)\le 2^{d_p}+2^{d_q}
\le 2^{d_p+d_q}+1\le 2^{r-2}+1.
\]
If $n=3s+2$, then $r=3$ and $w_p(R)+w_q(R)\le 3$,
contrary to $w_p(R)+w_q(R)\ge 4$.
If $n=3s+1$, then $r=4$ and $w_p(R)+w_q(R)\le 5$,
contrary to $w_p(R)+w_q(R)\ge 7$.
This completes the proof of the claim.
		\end{proof}
		
Recall that $a_1$ and $a_2$ are true twins in $H$ but not
in $G$. Thus at least one of $p$ and $q$ is adjacent to
exactly one of $a_1$ and $a_2$. The same holds for $b_1$
and $b_2$.

We first make an observation that will be used in both cases.
Suppose that, for each $x\in\{p,q\}$, any two distinct
vertices of $Z_x(J)$ are adjacent. By symmetry, we may assume
that $pa_1\notin E(G)$ and $pa_2\in E(G)$. Since
$a_1\in Z_p(J)$ and $a_1$ has no neighbour in $B$, it
follows that $p$ is adjacent to every vertex of $B$.
Consequently, $q$ must be adjacent to exactly one of
$b_1$ and $b_2$. We may assume that $qb_1\notin E(G)$
and $qb_2\in E(G)$. By the same argument, $q$ is adjacent
to every vertex of $A$. Hence
\begin{equation}\label{eq:J-neighbours}
	a_1\in Z_p(J)\subseteq\{a,a_1\},\qquad
	b_1\in Z_q(J)\subseteq\{b,b_1\}.
\end{equation}
		
		\medskip
		\noindent\textbf{Case 1.} $n=3s+2$.
		
Here $t=s-2$, $R=J$ and $\alpha(J)=2$. Since
$\alpha(J[Z_x(J)])\le\alpha(J)-1=1$ for each $x\in\{p,q\}$,
any two distinct vertices of $Z_x(J)$ are adjacent.
By~\eqref{eq:J-neighbours}, we have
$w_x(J)=|Z_x(J)|\le 2$ for each $x\in\{p,q\}$.
Since $w_p(J)+w_q(J)\ge 4$, it follows that
$w_p(J)=w_q(J)=2$.
		
		Each of $P,Q$ is a product of $t$ factors in $\{1,2\}$, so any
		product smaller than $2^t$ is at most $2^{t-1}$. If either product
		is smaller than $2^t$, the left-hand
		side of~\eqref{eq:seven} is at most $3\cdot2^t+2^8$, a
		contradiction for large $t$. Thus
		\[
		P=Q=2^t,\qquad Z_p(J)=\{a,a_1\},\qquad Z_q(J)=\{b,b_1\}.
		\]
	It follows that $\sigma(T)=\{00,01,10\}$ for every $T$ and
	\[
	\begin{aligned}
		(\sigma(a),\sigma(a_1),\sigma(a_2))&=(01,01,11),\\
		(\sigma(b),\sigma(b_1),\sigma(b_2))&=(10,10,11).
	\end{aligned}
	\]
		
		No vertex of $J$ has signature $00$. Hence the only possible
		maximum independent set containing both $p$ and $q$ consists of
		these two vertices and the unique vertex of signature $00$ in
		each $T$. By~\eqref{eq:seven}, $N_{pq}\ge1$, so $pq\notin E(G)$ and
		$N_{pq}=1$. This gives exactly the graph described in
		Theorem~\ref{thm:Falpha-main}\textup{(iii)}, a contradiction.
		
		\medskip
		\noindent\textbf{Case 2.} $n=3s+1$.
		
	Here $t=s-3$ and $R=J+E$, where $E\cong K_2$. Thus
	$\alpha(R)=3$. Recall that $w_p(R)+w_q(R)\ge7$.
	
	Suppose first that neither $p$ nor $q$ is adjacent to both
	endpoints of $E$. Then $Z_x(E)\ne\varnothing$ for each
	$x\in\{p,q\}$. Since $\alpha(R[Z_x(R)])\le2$, we have
	$\alpha(J[Z_x(J)])\le1$. Thus any two distinct vertices of
	$Z_x(J)$ are adjacent. By~\eqref{eq:J-neighbours},
	$|Z_p(J)|,|Z_q(J)|\le2$. Moreover, every independent set
	of size two in $R[Z_x(R)]$ consists of one vertex from
	$Z_x(J)$ and one from $Z_x(E)$. Since the endpoints of $E$
	have distinct signatures, $|Z_p(E)|+|Z_q(E)|\le3$. Hence
	\[
		w_p(R)+w_q(R)
		=|Z_p(J)|\,|Z_p(E)|+|Z_q(J)|\,|Z_q(E)|
		\le2\bigl(|Z_p(E)|+|Z_q(E)|\bigr)\le6,
	\]
	a contradiction.
	
	By symmetry, we may therefore assume that $p$ is adjacent
	to both endpoints of $E$. Then $\sigma(E)=\{10,11\}$ and
	$|Z_q(E)|=1$. As above, $\alpha(J[Z_q(J)])\le1$, so
	$w_q(R)=|Z_q(J)|\le3$. Since $Z_p(E)=\varnothing$,
	$w_p(R)$ is the number of independent sets of size two
	in $J[Z_p(J)]$.
	
	Let $X=Z_p(J)\cap V(A)$ and $Y=Z_p(J)\cap V(B)$.
	Since $ab$ is the only edge between $A$ and $B$, we have
	\[
	w_p(R)=|X|\,|Y|-\mathbf 1_{\{a,b\}\subseteq Z_p(J)}.
	\]
	
Suppose that $p$ is adjacent to exactly one of $a_1,a_2$
and exactly one of $b_1,b_2$. Then $|X|,|Y|\le2$, with
$a\in X$ and $b\in Y$ if both equalities hold. It follows
that $w_p(R)\le3$. Since $w_q(R)\le3$, this contradicts
$w_p(R)+w_q(R)\ge7$.

By symmetry, we may therefore assume that $p$ is adjacent
to both or neither of $a_1,a_2$. Since $a_1$ and $a_2$
have distinct signatures, $q$ must be adjacent to exactly
one of them. We may assume that $qa_1\notin E(G)$ and
$qa_2\in E(G)$. Since $a_1\in Z_q(J)$ and $a_1$ has no
neighbour in $B$, $q$ must be adjacent to every vertex
of $B$. Hence $Z_q(J)\subseteq\{a,a_1\}$ and $w_q(R)\le2$.
Moreover, since $b_1$ and $b_2$ have distinct signatures,
$p$ is adjacent to exactly one of them. We may assume that
$pb_1\notin E(G)$ and $pb_2\in E(G)$.
	
	Thus $X\subseteq V(A)$ and $Y\subseteq\{b,b_1\}$.
	It follows that $w_p(R)\le3\cdot2-1=5$, with equality
	only if $X=V(A)$ and $Y=\{b,b_1\}$. Since
	$w_p(R)+w_q(R)\ge7$, we have $w_p(R)=5$ and $w_q(R)=2$.
	Consequently,
	\[
	Z_p(J)=V(A)\cup\{b,b_1\},\qquad Z_q(J)=\{a,a_1\}.
	\]
	Hence
	\[
	\begin{aligned}
		(\sigma(a),\sigma(a_1),\sigma(a_2))&=(00,00,01),\\
		(\sigma(b),\sigma(b_1),\sigma(b_2))&=(01,01,11).
	\end{aligned}
	\]
	
	If either $P$ or $Q$ were less than $2^t$, it would be at
	most $2^{t-1}$. The left-hand side of~\eqref{eq:seven}
	would then be at most $6\cdot2^t+2^8$, a contradiction
	for sufficiently large $t$. Thus $P=Q=2^t$, and every
	triangle component of $H$ has signature set $\{00,01,10\}$.
	
	Finally,~\eqref{eq:seven} gives $N_{pq}\ge2$, so
	$pq\notin E(G)$. Since $a$ and $a_1$ are the only vertices
	of $R$ of signature $00$ and $\alpha(G)=t+3$, every maximum
	independent set containing both $p$ and $q$ consists of
	$p,q$, one of $a,a_1$ and the unique vertex of signature
	$00$ in each triangle component of $H$. Hence $N_{pq}=2$
	and
	\[
	\mis_\alpha(G)=16\cdot3^{s-3}+7\cdot2^{s-3}+2.
	\]
	This is precisely the graph described in
	Theorem~\ref{thm:Falpha-main}\textup{(ii)}, again
	contradicting the choice of $G$. This completes the proof.
	\end{proof}

	\section*{Acknowledgments}
	This work was supported by the National Natural Science Foundation of China (Grant No. 12671397).
	
	\section*{Declaration on the use of generative AI}
The authors used ChatGPT to assist in discussing proof strategies, checking proofs, and
improving the exposition. The authors take full responsibility for the mathematical
arguments, results, and conclusions, all of which were carefully reviewed and verified by
them.

	\section*{Data Availability}
	Data sharing is not applicable to this paper as no datasets were generated or analyzed during the current study.
	
	\section*{Conflict of interest}
	The authors declare that they have no conflicts of interest.

\end{document}